\documentclass[11pt,letterpaper,reqno]{amsart}
\usepackage[letterpaper,textwidth=5.8in,textheight=8.55in,centering,headheight=14pt,headsep=18pt]{geometry}
\usepackage[T1]{fontenc}
\usepackage{lmodern,amssymb,mathtools,mathrsfs}
\usepackage[unicode,hidelinks,pdftitle={Convexity of entire graphical translators},pdfauthor={Tsz-Kiu Aaron Chow and Jingze Zhu},pdfsubject={Research draft}]{hyperref}
\newtheorem{thm}{Theorem}[section]
\newtheorem{prop}[thm]{Proposition}
\newtheorem{lemma}[thm]{Lemma}

\newcommand{\R}{\mathbb R}
\newcommand{\Div}{\operatorname{div}}
\numberwithin{equation}{section}
\allowdisplaybreaks[2]
\title[Convexity of entire graphical translators]{Convexity of entire graphical translators}

\author{Tsz-Kiu Aaron Chow}
\address{Department of Mathematics, The Hong Kong University of Science and Technology, Clear Water Bay, Kowloon, Hong Kong}
\email{chowtka@ust.hk}
\thanks{The first author is partially supported by the Hong Kong General Research Fund \#26310426 of the Hong Kong Research Grants Council and the National Natural Science Foundation of China under the Young Scientists Fund (Category C), Grant No.~NSFC26SC44.}

\author{Jingze Zhu}
\address{Institute of Geometry and Physics, USTC, No. 99 Xiupu Road, Shanghai 201315, China}
\email{zhujz3@ustc.edu.cn}
\date{}

\begin{document}
\begin{abstract}
We prove that every entire graphical translator for mean curvature flow in $\R^{n+1}$ is convex for $2\leq n\leq7$. In view of the examples of D\'avila-del Pino-Wei, this dimension bound is sharp and is equal to that in the classical Bernstein theorem for entire minimal graphs.
\end{abstract}
\maketitle

\section{Introduction}

Translators arise naturally in the study of the mean curvature flow. The graph of $u$ is a translator of mean curvature flow with velocity $e_{n+1}$ if and only if
\begin{equation}\label{eq:translator}
 \Div\left(\frac{Du}{\sqrt{1+|Du|^2}}\right) =\frac{1}{\sqrt{1+|Du|^2}}\qquad\text{in }\R^n,
\end{equation}
where $u:\R^n\to\R$ is a smooth function. In particular, every entire graphical translator has positive mean curvature. In this paper, we determine the dimensions in which it is necessarily convex.


In dimension two, X.-J.~Wang \cite[Theorem~1.1]{Wang} proved that every entire convex graphical translator is rotationally symmetric. Spruck-Xiao \cite[Theorem~1.1]{SpruckXiao} subsequently proved that every complete two-sided translator in $\R^3$ with nonnegative mean curvature is convex. For each $n\geq3$, Wang \cite[Theorem~1.2]{Wang} constructed entire convex graphical translators which are not rotationally symmetric.

Starting from the entire minimal graph of Bombieri-De Giorgi-Giusti \cite{BombieriDeGiorgiGiusti}, D\'avila-del Pino-Wei \cite{DavilaDelPinoWei} recently constructed nonconvex entire graphical translators for every $n\geq8$. Our main result shows that this dimension bound is sharp.

\begin{thm}\label{thm:convexity}
Let $2\leq n\leq7$. Then every smooth solution of \eqref{eq:translator} on $\R^n$ is convex.
\end{thm}

Thus the critical dimension for convexity of entire graphical translators is equal to that in the classical Bernstein problem for minimal graphs \cite{BombieriDeGiorgiGiusti,Simons}. For $n\geq3$, Spruck-Sun \cite{SpruckSun} proved convexity of complete translators under the assumption of uniform two-convexity. Xie-Yu \cite{XieYu} weakened this assumption to two-convexity. Theorem~\ref{thm:convexity} requires no curvature pinching, noncollapsing or growth assumption.

For entire convex solutions of \eqref{eq:translator}, Wang \cite[Theorem~1.3]{Wang} showed that, after suitable rotations, $R^{-2}u(Rx)$ converges to a quadratic polynomial as $R\to\infty$. The main step in our proof is to establish cylindrical asymptotics without assuming convexity. Let $M_t$ denote the graph of $u+t$. As $R\to\infty$, every backward limit of $R^{-1}M_{R^2t}$, $t<0$, is self-similar by Huisken's monotonicity formula \cite{Huisken} and splits off the vertical line by \eqref{eq:translation}.

In Sections~\ref{sec:limits} and~\ref{sec:stationary}, we derive stability inequalities from a one-sided area estimate. By Wickramasekera's extension \cite{Wickramasekera} of the regularity theorem of Schoen-Simon \cite{SchoenSimon}, the singular set of each backward limit at time $-1$ is at most discrete for $n\leq7$, hence empty by vertical translation invariance. Using the classification of mean convex self-shrinkers due to Huisken \cite{HuiskenClassification} and Colding-Minicozzi \cite{ColdingMinicozzi}, we show that every backward limit is either a shrinking round cylinder of multiplicity one or a stationary hyperplane of multiplicity two.

The main difficulty is to exclude the second possibility without assuming convexity. Such a limit occurs for the grim reaper cylinder over a strip. For convex ancient flows with positive mean curvature, Bourni-Langford-Lynch \cite[Theorem~1.3]{BourniLangfordLynch} showed that the backward rescalings converge to a double plane if and only if the enclosed regions sweep out a slab. In our setting, since $u$ is defined on all of $\R^n$, $M_t$ leaves every compact set as $t\to-\infty$.

Suppose that a backward limit is a double plane. Following White \cite{WhiteSize}, we show in Section~\ref{sec:two-sheets} that the convergence is smooth in two sheets. In Section~\ref{sec:double-plane}, we use the nesting of the regions above $M_t$ and the parabolic Harnack inequality to compare the separation of the sheets at successive scales. This allows us to represent both sheets as graphs over disks much larger than the parabolic scale, with heights growing more slowly than any positive power of that scale. We then use the interior H\"older estimate to deduce that $M_t$ meets a fixed ball for all sufficiently negative times, a contradiction.

Thus every backward limit is a shrinking round cylinder of multiplicity one. In Section~\ref{sec:convexity}, we conclude that $u$ is convex by the uniqueness and classification results of Bamler-Lai \cite{BamlerLaiCylindrical,BamlerLaiClassification}.

\medskip
\noindent\textbf{Disclosure of AI tools.} In preparing this paper, the authors used ChatGPT 6 to search the literature, explore mathematical ideas, and perform symbolic calculations. The authors independently verified all proofs and calculations.

\section{Limits of graphical translators}\label{sec:limits}

Let $M_0=\{(x,u(x)):x\in\R^n\}$ be a smooth entire graphical translator with velocity $e=e_{n+1}$. Translating vertically, we may assume $u(0)=0$. Let
\[
 K_t=\{(x,z)\in\R^{n+1}:z\geq u(x)+t\},\qquad M_t=\partial K_t\qquad(t\in\R).
\]
For a measurable set $E\subset\R^{n+1}$, we write
$|E|=\mathcal H^{n+1}(E)$.

Then $M_t$ moves by mean curvature and
\begin{equation}\label{eq:sweep}
 K_s\subset\operatorname{Int}K_t\quad(s>t),\qquad \bigcup_{t<0}\operatorname{Int}K_t=\R^{n+1}.
\end{equation}
For $p_j\in\R^{n+1}$ and $R_j>0$, let
\[
 K_t^j=R_j^{-1}(K_{R_j^2t}-p_j),\qquad M_t^j=\partial K_t^j .
\]
We denote by $\mu_t=\mathcal H^n\llcorner M_t$ and $\mu_t^j=\mathcal H^n\llcorner M_t^j$ the area measures of $M_t$ and $M_t^j$, respectively. For every $h\in\R$ we have
\begin{equation}\label{eq:translation}
 K_t^j+he=K_{t+h/R_j}^j,\qquad M_t^j+he=M_{t+h/R_j}^j .
\end{equation}

We recall the one-sided minimization property of mean convex hypersurfaces (cf.~White \cite[Theorems~3.5 and~3.8]{WhiteSize} and Haslhofer-Kleiner \cite[Remark~2.6]{HaslhoferKleiner}). The outward unit normal to $M_t^j$ is the restriction of the vector field $\nu_j(y)=\nu(p_j+R_jy)$, where
\[
 \nu(x,z)=\frac{(Du(x),-1)}{\sqrt{1+|Du(x)|^2}},\qquad \Div\nu=\Div\left(\frac{Du}{\sqrt{1+|Du|^2}}\right) =-\langle\nu,e\rangle .
\]
Thus $0<\Div\nu_j=-R_j\langle\nu_j,e\rangle\leq R_j$. For a bounded piecewise smooth domain $D$ with outward unit normal $\nu_D$ and $\partial D$ transverse to $M_t^j$, the divergence theorem gives
\begin{equation}\label{eq:one-sided-area}
 \mu_t^j(D)=\int_{\partial D\setminus K_t^j}\langle\nu_j,\nu_D\rangle\,d\mathcal H^n -\int_{D\setminus K_t^j}\Div\nu_j\,dy \leq\mathcal H^n(\partial D\setminus K_t^j).
\end{equation}
By approximation, $\mu_t^j(D)\leq\mathcal H^n(\partial D\setminus\operatorname{Int}K_t^j)$ in general. In particular,
\begin{equation}\label{eq:area}
 \mu_t^j(B_r(y))\leq C r^n
\end{equation}
for all $y\in\R^{n+1}$ and $r>0$, where $C$ depends only on $n$.

Integrating $\Div\nu_j$ over $B_r(y)\cap K_t^j$ gives
\[
 \mu_t^j(B_r(y))\leq R_j|B_r(y)\cap K_t^j| +\mathcal H^n(\partial B_r(y)\cap K_t^j).
\]
Hence, by \eqref{eq:one-sided-area} and the isoperimetric inequality,
\[
 \begin{aligned}
 C^{-1}|B_r(y)\setminus K_t^j|^{\frac n{n+1}} &\leq 2\frac{d}{dr}|B_r(y)\setminus K_t^j|,\\
 C^{-1}|B_r(y)\cap K_t^j|^{\frac n{n+1}} &\leq 2\frac{d}{dr}|B_r(y)\cap K_t^j|+R_j|B_r(y)\cap K_t^j|
 \end{aligned}
\]
for almost every $r>0$. Using $|B_r(y)\cap K_t^j|^{1/(n+1)}\leq Cr$ and integrating, we obtain
\begin{equation}\label{eq:volume}
 \begin{aligned}
 |B_r(y)\setminus K_t^j|&\geq c r^{n+1} &&\text{if }y\notin\operatorname{Int}K_t^j,\\
 |B_r(y)\cap K_t^j|&\geq c r^{n+1} &&\text{if }y\in K_t^j\text{ and }R_jr\leq c ,
 \end{aligned}
\end{equation}
where $c>0$ depends only on $n$.

We write $\mathcal K^j=\{(y,t):y\in K_t^j\}$. For $\tau<t$, let
\[
 \Phi_{y,t}(z,\tau)=\frac{1}{(4\pi(t-\tau))^{n/2}}e^{-\frac{|z-y|^2}{4(t-\tau)}} .
\]
For a Brakke flow $\mu=(\mu_t)$ satisfying \eqref{eq:area}, we define the Gaussian density at $(y,t)$ and scale $r>0$ by
\[
 \Theta_\mu(y,t,r)=\int\Phi_{y,t}(z,t-r^2)\,d\mu_{t-r^2}(z).
\]
By Huisken's monotonicity formula \cite{Huisken,WhiteBoundary}, this quantity is nondecreasing in $r$. Its limit as $r\downarrow0$ is the Gaussian density at $(y,t)$.

\begin{lemma}\label{lem:compactness}
After passing to a subsequence, $\mathcal K^j$ converges locally in the Hausdorff sense to a closed set $\mathcal K^\infty$ with nested time slices $K_t^\infty$, and $\mu_t^j\rightharpoonup\mu_t^\infty$ for every $t$, where $\mu^\infty=(\mu_t^\infty)$ is an integral Brakke flow with spacetime support $\partial\mathcal K^\infty$. Moreover,
\[
 \lim_{j\to\infty}\partial\mathcal K^j =\partial\mathcal K^\infty, \qquad (\partial\mathcal K^\infty)_t=\partial K_t^\infty .
\]
Every compact subset of $\operatorname{Int}\mathcal K^\infty$ lies in $\operatorname{Int}\mathcal K^j$ for all sufficiently large $j$. At each $(y,t)\in\partial\mathcal K^\infty$ we have $\Theta_{\mu^\infty}(y,t,r)\geq1$ for all $r>0$. If $\lim_{r\downarrow0}\Theta_{\mu^\infty}(y,t,r)=1$, the flows $(M_s^j)$ converge smoothly with multiplicity one near $(y,t)$.
\end{lemma}
\begin{proof}
By \eqref{eq:area} and \cite[Theorems~10.1 and~10.2]{WhiteBoundary}, we may assume that
\[
 \mu_t^j\rightharpoonup\mu_t^\infty\quad(t\in\R),\qquad \mathcal K^j\longrightarrow\mathcal K^\infty,\qquad \partial\mathcal K^j\longrightarrow E ,
\]
where the last two limits are locally in the Hausdorff sense. By \eqref{eq:sweep}, $K_s^\infty\subseteq K_t^\infty$ for $s>t$.

Let $(y_j,t_j)\in\partial\mathcal K^j$ converge to $(y,t)\in E$. For $s<t$ and $0<r\leq\sqrt{t_j-s}$, monotonicity, \eqref{eq:area} and weak convergence at time $s$ give
\[
 1\leq\Theta_{\mu^j}(y_j,t_j,r) \leq\Theta_{\mu^j}(y_j,t_j,\sqrt{t_j-s}) \longrightarrow\Theta_{\mu^\infty}(y,t,\sqrt{t-s}).
\]
If the Gaussian density at $(y,t)$ is one, we choose $s$ so that the limit is less than $1+\varepsilon$, with $\varepsilon$ as in White's local regularity theorem \cite[Theorem~3.1]{WhiteRegularity}. Since $(y_j,t_j)$ was arbitrary, the theorem applies in a fixed neighborhood of $(y,t)$ for all large $j$.

By \eqref{eq:area}, the contribution from $\R^{n+1}\setminus B_{Cr}(y)$ to $\Theta_{\mu^\infty}(y,t,r)$ is at most $\frac12$ for $C=C(n)$ sufficiently large. Hence, for every $r>0$,
\[
 \mu_{t-r^2}^\infty(B_{Cr}(y))\geq c r^n .
\]
On the other hand, weak convergence at each fixed time gives $\operatorname{spt}\mu_t^\infty\subseteq E_t$. Letting $r\downarrow0$, we obtain
\[
 E=\overline{\{(y,t):y\in\operatorname{spt}\mu_t^\infty\}} .
\]

For $Cr<L$, Fubini's theorem gives
\[
 \begin{aligned}
 c r^n|E_t\cap B_L(0)| &\leq\int_{E_t\cap B_L(0)}\mu_{t-r^2}^\infty(B_{Cr}(y))\,dy\\
 &\leq C r^{n+1}\mu_{t-r^2}^\infty(B_{2L}(0))\\
 &\leq C r^{n+1}L^n .
 \end{aligned}
\]
Letting $r\downarrow0$ gives $|E_t|=0$ for every $t$. On each open ball with closure disjoint from $E$, $\mathbf 1_{\mathcal K^j}$ is constant for large $j$ and agrees with $\mathbf 1_{\mathcal K^\infty}$. Hence
\begin{equation}\label{eq:volume-convergence}
 \mathbf 1_{K_t^j}\longrightarrow\mathbf 1_{K_t^\infty} \quad\text{in }L^1_{\mathrm{loc}}(\R^{n+1})\quad\text{for every }t .
\end{equation}
If $B_{2r}(y)\subset K_t^\infty$, then \eqref{eq:volume} and \eqref{eq:volume-convergence} give $\overline B_r(y)\subset\operatorname{Int}K_t^j$ for all large $j$. By comparison with shrinking spheres and \eqref{eq:sweep},
\[
 B_{r/\sqrt2}(y)\times\left(-\infty,t+\frac{r^2}{4n}\right) \subseteq\operatorname{Int}\mathcal K^j .
\]
Thus $(y,t)\notin E$, and hence
\[
 \partial K_t^\infty\subseteq(\partial\mathcal K^\infty)_t \subseteq E_t\subseteq\partial K_t^\infty .\qedhere
\]
\end{proof}

Every limit of parabolic rescalings of $(K_t^\infty,\mu_t^\infty)$ is also a limit of rescalings of the original flow. By \eqref{eq:area} and \cite[Corollary~5.7]{WhiteBoundary}, $t\mapsto\mu_t^j(\varphi)-C_\varphi t$ is nonincreasing for $0\leq\varphi\in C_c^2(\R^{n+1})$, with $C_\varphi$ independent of $j$. Hence, for a countable dense family of such $\varphi$, it suffices to take a diagonal sequence at rational times and at the discontinuities of the limiting functions.

\begin{lemma}\label{lem:multiplicity}
Suppose that in an open cylinder the hypersurfaces $\partial K_t^\infty$ are smooth graphs over a fixed ball and depend smoothly on $t$. The following assertions hold in the cylinder.
\begin{itemize}
\item[\textup{(i)}] If $K_t^\infty$ contains the region on one side of the graph, then $M_t^j\to\partial K_t^\infty$ smoothly with multiplicity one.
\item[\textup{(ii)}] If $K_t^\infty=\partial K_t^\infty$, then $K_t^\infty$ is a fixed minimal graph and $\mu_t^\infty=2\mathcal H^n\llcorner K_t^\infty$.
\end{itemize}
\end{lemma}
\begin{proof}
We argue as in \cite[Theorems~3.9 and~5.4]{WhiteSize}. Fix a relatively compact disk $D$ in the graph at time $t$ and let $T_h$ be the open normal tube of radius $h$ over $D$. We first prove \textup{(i)}. Note that one face of $T_h$ lies in $\operatorname{Int}K_t^j$ for large $j$ by Lemma~\ref{lem:compactness}. By \eqref{eq:one-sided-area}, we have
\[
 \mu_t^\infty(D)\leq\liminf_{j\to\infty}\mu_t^j(T_h) \leq \begin{cases}
 \mathcal H^n(D)+O(h)&\text{in \textup{(i)}},\\
 2\mathcal H^n(D)+O(h)&\text{in \textup{(ii)}}.
 \end{cases}
\]
Letting $h\downarrow0$ then gives $\mu_t^\infty\leq\mathcal H^n\llcorner\partial K_t^\infty$. Since the graphs vary smoothly with $t$, Lemma~\ref{lem:compactness} and \eqref{eq:area} give
\[
 1\leq\lim_{r\downarrow0}\Theta_{\mu^\infty}(y,t,r)\leq1 \qquad(y\in\partial K_t^\infty).
\]
This proves \textup{(i)}.

We next prove \textup{(ii)}. If $K_s^\infty\subseteq K_t^\infty$ for $s>t$, then $K_s^\infty=K_t^\infty$, as both of them are graphs over the same ball. We denote this graph by $M$. For almost every $t$, the first variation formula gives
\[
 \int_M\Div_M X\,d\mu_t^\infty=0\qquad(X\in C_c^1(M,TM)).
\]
Hence, by integrality and the preceding area estimate,
\[
 \mu_t^\infty=m(t)\,\mathcal H^n\llcorner M,\qquad m(t)\in\{0,1,2\}.
\]
Extend $0\leq\varphi\in C_c^\infty(M)$ to a nonnegative test function with $D^\perp\varphi=0$ on $M$. By Brakke's inequality,
\[
 \mu_b^\infty(\varphi)+\int_a^b\int_M\varphi|\mathbf H_M|^2\,d\mu_t^\infty\,dt \leq\mu_a^\infty(\varphi)\qquad(a<b).
\]
In particular, $\mu_b^\infty\leq\mu_a^\infty$ for $a<b$. We claim that $m=2$ almost everywhere. Suppose otherwise. Then $\mu_a^\infty\leq\mathcal H^n\llcorner M$ for some $a$. Fix $b>a$ and $y\in M$. Since $\mu_{b-r^2}^\infty\leq\mu_a^\infty$ for $0<r^2<b-a$, Lemma~\ref{lem:compactness} and \eqref{eq:area} give
\[
 1\leq\lim_{r\downarrow0}\Theta_{\mu^\infty}(y,b,r)\leq1 .
\]
By Lemma~\ref{lem:compactness}, $M_b^j$ converges smoothly to $M$ with multiplicity one near $y$. Hence for small $\rho>0$, $K_b^j\cap B_\rho(y)$ contains a ball of radius $\rho/4$ for all large $j$. By \eqref{eq:volume-convergence},
\[
 0<\liminf_{j\to\infty}|K_b^j\cap B_\rho(y)|=|M\cap B_\rho(y)|=0 ,
\]
a contradiction.

For every $t$, we may now choose $b>t$ with $m(b)=2$. Consequently,
\[
 2\mathcal H^n\llcorner M=\mu_b^\infty\leq\mu_t^\infty\leq2\mathcal H^n\llcorner M .
\]
Substituting into Brakke's inequality gives $\mathbf H_M=0$.
\end{proof}

\begin{lemma}\label{lem:stationary-limit}
Suppose that $\inf_j R_j>0$. Let $S=\bigcap_{t\in\R}K_t^\infty$. As $\tau\to\infty$, we have
\[
 \mathcal K^\infty-(0,\tau)\longrightarrow S\times\R,\qquad \mu_{t+\tau}^\infty\rightharpoonup\mu_S\quad(t\in\R),
\]
where the first convergence is locally in the Hausdorff sense and $\mu_S$ is the weight measure of a stationary integral $n$-varifold with $\operatorname{spt}\mu_S=\partial S$. Moreover, $S$ and $\mu_S$ are invariant under translations in the direction $e$.
\end{lemma}
\begin{proof}
Let $0\leq\varphi\in C_c^\infty(\R^{n+1})$ and let $H_j=\Div\nu_j$ on $M_t^j$. Since the normal velocity is $-H_j\nu_j$, we have
\[
 \begin{aligned}
 -\frac{d}{dt}\left(\mu_t^j(\varphi)+\int_{K_t^j}|D\varphi|\right) &=\int H_j\big(\varphi H_j+\langle D\varphi,\nu_j\rangle+|D\varphi|\big)\,d\mu_t^j\\
 &\geq\int\varphi H_j^2\,d\mu_t^j .
 \end{aligned}
\]
Let $\mathbf H$ be the mean curvature vector of $\mu_t^\infty$. For almost every $t$ we have
\[
\begin{aligned}
 \int\varphi|\mathbf H|^2\,d\mu_t^\infty &=\sup_{X\in C_c^1(\{\varphi>0\},\R^{n+1})} \int\varphi\bigl(2\langle X,\mathbf H\rangle-|X|^2\bigr)\,d\mu_t^\infty\\
 &\leq\liminf_{j\to\infty}\int\varphi H_j^2\,d\mu_t^j .
\end{aligned}
\]
Indeed, if the lower limit is finite, we apply \cite[Theorem~4.4]{WhiteBoundary} on $\{\varphi>0\}$ along a subsequence attaining it. Integrating the differential inequality from $a$ to $b$ and applying \eqref{eq:volume-convergence} and Fatou's lemma, we obtain
\[
 \mu_b^\infty(\varphi)+\int_{K_b^\infty}|D\varphi| +\int_a^b\int\varphi|\mathbf H|^2\,d\mu_t^\infty\,dt \leq\mu_a^\infty(\varphi)+\int_{K_a^\infty}|D\varphi| .
\]
Since $K_t^\infty$ decreases to $S$,
\[
 \mu_t^\infty\rightharpoonup\mu_S\quad\text{as }t\to\infty,\qquad \lim_{\tau\to\infty}\int_{\tau+a}^{\tau+b}\int \varphi|\mathbf H|^2\,d\mu_t^\infty\,dt=0 .
\]
Taking $\varphi=1$ on $B_\ell$, we can choose $T_\ell\to\infty$ with $\mu_{T_\ell}^\infty$ integral and $\int_{B_\ell}|\mathbf H|^2\,d\mu_{T_\ell}^\infty\leq1/\ell$. Hence $\mu_S$ is stationary by \cite[Theorem~4.4]{WhiteBoundary}. By nesting, $\mathcal K^\infty-(0,\tau)\to S\times\R$, so $\operatorname{spt}\mu_S=\partial S$ by Lemma~\ref{lem:compactness}.

Passing to a subsequence, let $R_j^{-1}\to\lambda\geq0$. By \eqref{eq:translation}, $\mathcal K^\infty$ and the spacetime measure of $\mu^\infty$ are invariant under translation by $(he,\lambda h)$ for every $h\in\R$. Passing to the stationary limit, we conclude that $S$ and $\mu_S$ are invariant under translation by $he$.
\end{proof}

Let $\mu=(\mu_t)_{t<0}$ be an ancient integral Brakke flow satisfying \eqref{eq:area}. For $\tau<t$, we have
\begin{equation}\label{eq:gaussian-derivatives}
\begin{aligned}
 &\int\left(\sqrt{t-\tau}\,|D_y\Phi_{y,t}(z,\tau)|+(t-\tau)|\partial_t\Phi_{y,t}(z,\tau)|\right)\,d\mu_\tau(z)\\
 &\leq\frac{C}{(t-\tau)^{n/2}}\int e^{-\frac{|z-y|^2}{8(t-\tau)}}\,d\mu_\tau(z)\\
 &\leq C.
\end{aligned}
\end{equation}
Fix $s<-2|t|$. Taking $\tau=s$ and integrating along the segment joining $(0,0)$ to $(y,t)$, we obtain
\[
 \left|\Theta_\mu(y,t,\sqrt{t-s})-\Theta_\mu(0,0,\sqrt{-s})\right| \leq C\left(\frac{|y|}{\sqrt{-s}}+\frac{|t|}{-s}\right).
\]
Consequently, $\lim_{r\to\infty}\Theta_\mu(y,t,r)$ is independent of $(y,t)$.

Suppose that $\Theta_\mu(0,0,r)$ is independent of $r$. We claim that
\[
 \mu_t(\sqrt{-t}\,A)=(-t)^{n/2}\mu_{-1}(A)\qquad(t<0)
\]
for every Borel set $A\subset\R^{n+1}$. Fix $a<b<0$. By the monotonicity formula \cite[\S\S6--7]{WhiteBoundary},
\[
 \int_a^b\int\frac{e^{|x|^2/(4t)}}{(4\pi(-t))^{n/2}} \left|\mathbf H-\frac{x^\perp}{2t}\right|^2\,d\mu_t\,dt \leq\Theta_\mu(0,0,\sqrt{-a})-\Theta_\mu(0,0,\sqrt{-b})=0 .
\]
Hence $2t\mathbf H=x^\perp$ almost everywhere with respect to $d\mu_t\,dt$. For $0\leq\varphi\in C_c^\infty(\R^{n+1})$, let $\varphi_t(x)=(-t)^{-n/2}\varphi(x/\sqrt{-t})$. By Brakke's inequality and the first variation formula applied to $\varphi_t x$,
\[
 \begin{aligned}
 &\int\varphi_b\,d\mu_b-\int\varphi_a\,d\mu_a\\
 &\leq\int_a^b\int\bigl(\partial_t\varphi_t+\langle D\varphi_t,\mathbf H\rangle -\varphi_t|\mathbf H|^2\bigr)\,d\mu_t\,dt\\
 &=-\int_a^b\frac1{2t}\int\bigl(n\varphi_t+\langle D\varphi_t,x^\top\rangle +\varphi_t\langle x,\mathbf H\rangle\bigr)\,d\mu_t\,dt\\
 &=0 .
 \end{aligned}
\]
Consequently,
\[
 (-b)^{-n/2}\mu_b(\sqrt{-b}\,\cdot) \leq(-a)^{-n/2}\mu_a(\sqrt{-a}\,\cdot).
\]
Since both measures have the same integral against the strictly positive function $e^{-|x|^2/4}$, equality holds. This proves the claim.

A \emph{backward limit} is the restriction to $t<0$ of a limit in Lemma~\ref{lem:compactness} with $p_j=0$ and $R_j\to\infty$. For $\mu_t=\mathcal H^n\llcorner M_t$ we have
\[
 \Theta_{\mu^\infty}(0,0,r) =\lim_{j\to\infty}\Theta_\mu(0,0,R_jr) =\lim_{s\to\infty}\Theta_\mu(0,0,s).
\]
Thus $(\mu_t^\infty)_{t<0}$ is self-similar. By Lemma~\ref{lem:compactness}, $\partial(K_t^\infty/\sqrt{-t})=\partial K_{-1}^\infty$ for $t<0$. For $x\notin\partial K_{-1}^\infty$, the curve $t\mapsto(\sqrt{-t}\,x,t)$ does not meet $\partial\mathcal K^\infty$. Consequently, $K_t^\infty=\sqrt{-t}\,K_{-1}^\infty$. By \eqref{eq:translation} and self-similarity, both $K_t^\infty$ and $\mu_t^\infty$ are invariant under translations in the direction $e$.

\section{Stationary and self-similar limits}\label{sec:stationary}

Suppose $2\leq n\leq7$. Let $(K_t^\infty,\mu_t^\infty)$ be a backward limit or a stationary limit invariant under translations in the direction $e$.

By Section~\ref{sec:limits}, $\operatorname{spt}\mu_{-1}^\infty=\partial K_{-1}^\infty$. For every bounded piecewise smooth domain $D$, \eqref{eq:one-sided-area} and Lemma~\ref{lem:compactness} give
\begin{equation}\label{eq:limit-area}
\begin{aligned}
 \mu_{-1}^\infty(D) &\leq\liminf_{j\to\infty}\mu_{-1}^j(D)\\
 &\leq\limsup_{j\to\infty}\mathcal H^n(\partial D\setminus\operatorname{Int}K_{-1}^j) \\
 &\leq\mathcal H^n(\partial D\setminus\operatorname{Int}K_{-1}^\infty).
\end{aligned}
\end{equation}
We write $x=(y,z)=y+ze$, where $y\in e^\perp$. Let $\Gamma\times\R$ be a connected component of the regular part of $\partial K_{-1}^\infty$, with $\Gamma\subset e^\perp$.

\begin{lemma}\label{lem:transverse-stability}
If $H=0$ on $\Gamma\times\R$, then
\[
 \int_\Gamma |A|^2\varphi^2\leq\int_\Gamma|\nabla\varphi|^2 \qquad\text{for every }\varphi\in C_c^\infty(\Gamma).
\]
\end{lemma}
\begin{proof}
Let $m$ be the multiplicity of $\Gamma\times\R$. By Lemma~\ref{lem:multiplicity}, $m$ is the number of sides of $\Gamma\times\R$ exterior to $K_{-1}^\infty$. Let $\Omega\Subset\Gamma$ be a smooth domain and let $0\leq\varphi\in C_c^\infty(\Omega)$. For $s>0$ sufficiently small, let
\[
 D_s=\{y+\xi:y\in\Omega,\ \xi\in e^\perp,\ \xi\perp T_y\Gamma,\ |\xi|<s\varphi(y)+s^3\}.
\]
Applying \eqref{eq:limit-area} to $D_s\times(-L,L)$, dividing by $2L$ and letting $L\to\infty$, we obtain
\[
 m\mathcal H^{n-1}(\Omega) \leq\mathcal H^{n-1}\{y\in\partial D_s:(y,0)\notin\operatorname{Int}K_{-1}^\infty\}.
\]
Let $\nu$ be a local unit normal to $\Gamma$ pointing into the complement of $K_{-1}^\infty$. In a principal frame, the Jacobian of $y\mapsto y+(s\varphi+s^3)\nu$ is
\[
\begin{aligned}
 &\prod_{i=1}^{n-1}\bigl(1+(s\varphi+s^3)\lambda_i\bigr) \left(1+s^2\sum_{i=1}^{n-1} \frac{(\nabla_i\varphi)^2}{(1+(s\varphi+s^3)\lambda_i)^2}\right)^{1/2}\\
 &\qquad=1+\frac{s^2}{2}\bigl(|\nabla\varphi|^2-|A|^2\varphi^2\bigr)+O(s^3),
\end{aligned}
\]
since $\sum_{i=1}^{n-1}\lambda_i=0$. The part of $\partial D_s$ over $\partial\Omega$ has area $O(s^3)$. Hence
\[
 0\leq\frac{ms^2}{2}\int_\Omega\bigl(|\nabla\varphi|^2-|A|^2\varphi^2\bigr)+O(s^3).
\]
Dividing by $s^2$ and letting $s\downarrow0$ gives the assertion for nonnegative test functions. For arbitrary $\varphi\in C_c^\infty(\Gamma)$, applying this inequality to $\sqrt{\varphi^2+\varepsilon^2}-\varepsilon$ gives
\begin{align*}
 \int_\Gamma |A|^2\varphi^2 &=\lim_{\varepsilon\downarrow0}\int_\Gamma |A|^2\bigl(\sqrt{\varphi^2+\varepsilon^2}-\varepsilon\bigr)^2\\
 &\leq\int_\Gamma|\nabla\varphi|^2 .\qedhere
\end{align*}
\end{proof}

\begin{prop}\label{prop:stationary-classification}
Let $(S,\mu_S)$ be a stationary limit invariant under translations in the direction $e$. If $\mu_S\ne0$, then $S$ is a closed halfspace, a hyperplane, or a closed slab of positive width. Moreover,
\[
 \mu_S=\begin{cases}
 2\mathcal H^n\llcorner S &\text{if $S$ is a hyperplane},\\
 \mathcal H^n\llcorner\partial S &\text{otherwise}.
 \end{cases}
\]
\end{prop}
\begin{proof}
On each component $\Gamma\times\R$ of the regular part of $\partial S$, Lemma~\ref{lem:transverse-stability} gives
\[
 \int_{\Gamma\times\R}|A|^2\varphi^2 \leq\int_{\Gamma\times\R}|\nabla_\Gamma\varphi|^2 \leq\int_{\Gamma\times\R}|\nabla\varphi|^2 \qquad(\varphi\in C_c^\infty(\Gamma\times\R)).
\]

Suppose that the support of a tangent cone is the union of three or more distinct half-hyperplanes with common boundary $\R^{n-1}\times\{0\}$ (cf.~\cite[Theorem~7.2]{WhiteSize}). By Section~\ref{sec:limits}, the cone is again a stationary limit. Let $S'$ be the corresponding closed set. The half-hyperplanes intersect $\{0\}\times\R^2$ in rays. By Lemma~\ref{lem:multiplicity}, the multiplicity of each ray equals the number of adjacent sectors disjoint from $S'$.

Since each ray bounds such a sector, at least two sectors are disjoint from $S'$, one of angle less than $\pi$. After a rotation, we may write this sector as
\[
 \{(y_1,y_2)\in\R^2:|y_2|<ay_1\}
\]
for some $a>0$. Let $m$ be the sum of the multiplicities of its two boundary rays. Hence, for $b>a$ sufficiently close to $a$, precisely $m-2$ of the two rays $y_2=\pm by_1$, $y_1>0$, are disjoint from $S'$. Applying \eqref{eq:limit-area} to
\[
 (-L,L)^{n-1}\times\{(y_1,y_2):0<y_1<1,\ |y_2|<by_1\},
\]
dividing by $(2L)^{n-1}$ and letting $L\to\infty$, we obtain
\[
 m\sqrt{1+a^2}\leq 2b+(m-2)\sqrt{1+b^2}.
\]
Letting $b\downarrow a$ gives $\sqrt{1+a^2}\leq a$, a contradiction.

By Wickramasekera \cite[\S3, Remark~\textup{(3)} and Theorem~3.1]{Wickramasekera}, the singular set of $\partial S$ is at most discrete. Since it is invariant under translations in the direction $e$, it is empty. Fix $p\in\partial S$ and let $R_j\to\infty$. By \eqref{eq:area},
\[
 R_j^{-n}\mu_S(B_{2R_j}(p))\leq C.
\]
By the compactness assertion of the same theorem, a subsequence of $R_j^{-1}(\partial S-p)$ converges smoothly near the origin, since the limit is again invariant under translations in the direction $e$. Hence
\[
 R_j|A_{\partial S}|(p) =|A_{R_j^{-1}(\partial S-p)}|(0)\leq C.
\]
Letting $j\to\infty$ gives $|A_{\partial S}|(p)=0$. After a rotation, we may write
\[
 \partial S=\bigcup_i\bigl(\R^n\times\{h_i\}\bigr).
\]
Let $m_i$ denote the multiplicity of $\R^n\times\{h_i\}$. For $a<b$ distinct from the $h_i$, \eqref{eq:limit-area} applied to $B_R^n\times(a,b)$ gives
\[
 \sum_{a<h_i<b}m_i\leq\#\{t\in\{a,b\}:(0,t)\notin S\}+\frac{n(b-a)}R .
\]
Letting $R\to\infty$ and then $a\to-\infty$, $b\to\infty$ gives $\sum_i m_i\leq2$. If there are two hyperplanes, then we have $m_1=m_2=1$ and $(0,a),(0,b)\notin S$, whenever $a<h_1<h_2<b$. By Lemma~\ref{lem:multiplicity}, this implies $S=\R^n\times[h_1,h_2]$ . If there is only one hyperplane, the assertion follows from the same lemma.
\end{proof}

\begin{prop}\label{prop:backward-limits}
One of the following holds.
\begin{itemize}
\item[\textup{(i)}] Every backward limit is a shrinking round cylinder of multiplicity one whose axis contains $\R e$. After a suitable rotation, it takes the form
\[
 \mathbb S^k(\sqrt{-2kt})\times\R^{n-k},\qquad t<0,
\]
for some $1\leq k\leq n-1$.
\item[\textup{(ii)}] Every backward limit is a stationary hyperplane of multiplicity two containing~$\R e$.
\end{itemize}
In either case, the Gaussian density of the original flow $\mu=(\mathcal H^n\llcorner M_t)_{t\in\R}$ satisfies
\[
 \Theta_\mu(p,t,r)\leq2\qquad(p\in\R^{n+1},\ t\in\R,\ r>0).
\]
\end{prop}
\begin{proof}
Let $(K_t^\infty,\mu_t^\infty)$ be a backward limit. By Section~\ref{sec:limits}, $\mu_{-1}^\infty$ is the weight measure of an integral $n$-varifold stationary for Gaussian area, so $2\mathbf H+x^\perp=0$.

We first determine its tangent cones. Fix $p\in\partial K_{-1}^\infty$ and a sequence $r_j\downarrow0$ defining a tangent cone at $p$. By Section~\ref{sec:limits}, we may assume that the parabolic rescalings about $(p,-1)$ by $r_j^{-1}$ converge. By self-similarity, the slice at time $t$ of the rescaled flow is the image of the slice at time zero under
\[
 x\longmapsto\frac{\sqrt{1-r_j^2t}\,(p+r_jx)-p}{r_j}.
\]
Moreover, we have
\[
 \frac{\sqrt{1-r_j^2t}\,(p+r_jx)-p}{r_j}=x-\frac{r_jt(p+r_jx)}{1+\sqrt{1-r_j^2t}}\longrightarrow x.
\]
The convergence is locally uniform in $(x,t)$ and the $n$-dimensional Jacobian $(1-r_j^2t)^{n/2}$ tends to one. Hence the limit is independent of $t$. It is invariant under translations in the direction $e$ by Section~\ref{sec:limits}. Since its support is a cone, Proposition~\ref{prop:stationary-classification} implies that it is a hyperplane of multiplicity one or two.

Let $\Gamma\times\R$ be a connected component of the regular part of $\partial K_{-1}^\infty$. We claim that for $\varphi\in C_c^\infty(\Gamma)$,
\begin{equation}\label{eq:horizontal-estimate}
 \int_\Gamma\bigl(|\nabla\varphi|^2-(|A|^2+\tfrac12)\varphi^2\bigr)e^{-|y|^2/4} \geq-2\int_\Gamma\varphi^2e^{-|y|^2/4}.
\end{equation}
If $H\not\equiv0$, Lemma~\ref{lem:multiplicity} gives smooth convergence with multiplicity one. With respect to the outward unit normal we have $H\geq0$ and, by \cite[(5.3)]{ColdingMinicozzi},
\[
 \Delta_\Gamma H-\tfrac12\langle y,\nabla_\Gamma H\rangle +\bigl(|A|^2-\tfrac12\bigr)H=0 .
\]
Hence $H>0$ by the strong maximum principle. Multiplying by $H^{-1}\varphi^2e^{-|y|^2/4}$ and integrating by parts, we obtain
\[
\begin{aligned}
 &\int_\Gamma\bigl(|\nabla\varphi|^2-(|A|^2+\tfrac12)\varphi^2\bigr)e^{-|y|^2/4}\\
 &=\int_\Gamma H^2\left|\nabla\frac{\varphi}{H}\right|^2e^{-|y|^2/4} -\int_\Gamma\varphi^2e^{-|y|^2/4}.
\end{aligned}
\]
If $H\equiv0$, then $y^\perp=0$ and $\Div_\Gamma y=n-1$. By Lemma~\ref{lem:transverse-stability} and integration by parts,
\[
\begin{aligned}
 0&\leq\int_\Gamma\left( |\nabla(e^{-|y|^2/8}\varphi)|^2-|A|^2e^{-|y|^2/4}\varphi^2\right)\\
 &=\int_\Gamma\left(|\nabla\varphi|^2-|A|^2\varphi^2 +\left(\frac{n-1}{4}-\frac{|y|^2}{16}\right)\varphi^2\right)e^{-|y|^2/4}.
\end{aligned}
\]
This gives \eqref{eq:horizontal-estimate} since $(n+1)/4\leq2$.

Fix $a\in\R$ and let $\varphi\in C_c^\infty(\Gamma\times(a-1,a+1))$. Applying \eqref{eq:horizontal-estimate} for each $z$ and using the Poincar\'e inequality on $(a-1,a+1)$, we obtain
\[
\begin{aligned}
 &\int_{\Gamma\times\R} \bigl(|\nabla\varphi|^2-(|A|^2+\tfrac12)\varphi^2\bigr)e^{-|x|^2/4}\\
 &\geq\int_{\Gamma\times\R}\bigl(|\partial_z\varphi|^2-2\varphi^2\bigr)e^{-|x|^2/4}\\
 &=\int_{\Gamma\times\R}\left( |\partial_z(e^{-|x|^2/8}\varphi)|^2+ \left(\frac{z^2}{16}-\frac94\right)\varphi^2e^{-|x|^2/4}\right)\\
 &\geq\frac{\pi^2-9}{4}\int_{\Gamma\times\R}\varphi^2e^{-|x|^2/4}\\
 &\geq0 .
\end{aligned}
\]
The first integral is the quadratic form associated with the second variation of Gaussian area (cf.~\cite[proof of Theorem~4.14]{ColdingMinicozzi}). Since the $n$-dimensional area element in the metric
\[
 e^{-\frac{|x|^2}{2n}}g_{\R^{n+1}}
\]
is $e^{-|x|^2/4}\,dA$, the regular part of $\partial K_{-1}^\infty$ is stable in this metric on each strip $|z-a|<1$. Since every tangent cone is supported on a hyperplane, the $\alpha$-structural hypothesis holds for $0<\alpha<1/2$. By \cite[Theorem~18.1]{Wickramasekera}, the singular set is at most discrete (cf.~\cite[Proposition~12.24]{ColdingMinicozzi} and \cite[Proposition~3.4]{ZhuEntropy}). As it is a union of lines parallel to $e$, it is empty.

By \cite[Corollary~1.2]{ColdingMinicozziFrankel}, $\partial K_{-1}^\infty$ is connected. As shown above, either $H\equiv0$, or $H>0$ and the multiplicity is one. By \eqref{eq:area}, $\partial K_{-1}^\infty$ has polynomial volume growth. Hence \cite[Theorem~0.17]{ColdingMinicozzi} and invariance under translations in the direction $e$ imply that $\partial K_{-1}^\infty$ is a hyperplane or a round cylinder with axis containing $\R e$. In the latter case $H>0$, so the multiplicity is one.

A hyperplane of multiplicity one would give
\[
 1\leq\Theta_\mu(0,0,r) \leq\lim_{R\to\infty}\Theta_\mu(0,0,R)=1 .
\]
By equality in the monotonicity formula and smoothness at $(0,0)$,
\[
 M_{-1}=r^{-1}M_{-r^2}\longrightarrow T_0M_0 \qquad\text{as }r\downarrow0,
\]
contrary to $H>0$. Finally, by Section~\ref{sec:limits} and Stone's computation \cite{Stone},
\[
\begin{aligned}
 \Theta_\mu(p,t,r) &\leq\lim_{R\to\infty}\Theta_\mu(0,0,R)\\
 &=\frac1{(4\pi)^{n/2}}\int e^{-|x|^2/4}\,d\mu_{-1}^\infty\\
 &=\begin{cases}
 \displaystyle\frac{e^{-k/2}}{(4\pi)^{k/2}}\, \mathcal H^k(\mathbb S^k(\sqrt{2k}))<2 &\text{for a cylinder},\\[4pt]
 2&\text{for a double plane}.
 \end{cases}
\end{aligned}
\]
Consequently, if one backward limit is a hyperplane of multiplicity two, then
\[
 \lim_{R\to\infty}\Theta_\mu(0,0,R)=2,
\]
which rules out a shrinking round cylinder as a backward limit.
\end{proof}

\section{Two-sheet convergence}\label{sec:two-sheets}

In this section, following White \cite[\S\S7--8]{WhiteSize}, we show that convergence to a hyperplane of multiplicity two is smooth in two sheets.

Suppose $2\leq n\leq7$. Let $(K_t^\infty,\mu_t^\infty)$ be a limit as in Lemma~\ref{lem:compactness}. By Proposition~\ref{prop:backward-limits} and \eqref{eq:area}, we have
\[
 \Theta_{\mu^\infty}(p,t,r)=\lim_{j\to\infty}\Theta_\mu(p_j+R_jp,R_j^2t,R_jr)\leq2
\]
for all $p\in\R^{n+1}$, $t\in\R$ and $r>0$. We write
\[
 Q_r(p,t)=B_r(p)\times(t-r^2,t+r^2),\qquad Q_r=Q_r(0,0).
\]

\begin{lemma}\label{lem:eternal-slab}
Let $(K_t^\infty,\mu_t^\infty)$ be a limit as in Lemma~\ref{lem:compactness}, with $\inf_j R_j>0$. Suppose that $\bigcap_{t\in\R}K_t^\infty\ne\varnothing$ and that no $K_t^\infty$ contains a halfspace. Then the flow is stationary and one of the following holds.
\begin{itemize}
\item[\textup{(i)}] $K_t^\infty$ is a hyperplane and $\mu_t^\infty=2\mathcal H^n\llcorner K_t^\infty$.
\item[\textup{(ii)}] $K_t^\infty$ is a closed slab of positive width and $\mu_t^\infty=\mathcal H^n\llcorner\partial K_t^\infty$.
\end{itemize}
\end{lemma}
\begin{proof}
By Lemma~\ref{lem:stationary-limit} and Proposition~\ref{prop:stationary-classification}, $S=\bigcap_{t\in\R}K_t^\infty$ is a hyperplane or a closed slab. In the latter case, let $P$ be the middle hyperplane of $S$. Then we have $P\times\R\subset\operatorname{Int}\mathcal K^\infty$.

Suppose that $S=P$ is a hyperplane. We claim that $R_j\to\infty$. Otherwise we may pass to a subsequence and fix $r>0$ with $rR_j\leq c$ for all $j$. For $p\in P$ and $t\in\R$, we can approximate $(p,t+1)$ by points of $\mathcal K^j$. By nesting there exist $y_j\in K_t^j$ with $y_j\to p$. By \eqref{eq:volume} and \eqref{eq:volume-convergence}, we have
\[
 cr^{n+1}\leq\lim_{j\to\infty}|K_t^j\cap B_r(y_j)| =|K_t^\infty\cap B_r(p)|\longrightarrow|P\cap B_r(p)|=0 \qquad(t\to\infty).
\]

Suppose first that for some $t\in\R$ and $p\in P\cap\partial K_t^\infty$ we have
\[
 \lim_{r\downarrow0}\Theta_{\mu^\infty}(p,t,r)>1 .
\]
Consider a tangent flow at $(p,t)$. By \eqref{eq:translation} and Section~\ref{sec:limits}, it is self-similar for negative times and invariant under translations in the direction $e$. Since \eqref{eq:limit-area} holds at time $-1$, the argument in the proof of Proposition~\ref{prop:backward-limits} gives either a shrinking round cylinder of multiplicity one or a stationary hyperplane of multiplicity two. Now
\[
 P-p\subseteq\frac{K_{t-r^2}^\infty-p}{r}\qquad(r>0).
\]
In the cylindrical case, nesting would imply that the solid cylinder $\overline B_{\sqrt{2k}}^{k+1}\times\R^{n-k}$ contains $P-p$, which is impossible. Consequently,
\[
 2=\lim_{\rho\downarrow0}\Theta_{\mu^\infty}(p,t,\rho)\leq\Theta_{\mu^\infty}(p,t,r)\leq2\qquad(r>0).
\]
By the equality case in Huisken's monotonicity formula, $(\partial K_{t-r^2}^\infty-p)/r$ is independent of $r>0$ and hence coincides with the hyperplane supporting the tangent flow. Since $P\subseteq K_s^\infty$ and $K_s^\infty$ contains no halfspace, we obtain
\[
 K_s^\infty=\partial K_s^\infty=P\qquad(s<t).
\]
The same conclusion holds for $s\geq t$ by nesting. This proves \textup{(i)} by Lemma~\ref{lem:multiplicity}\textup{(ii)}.

We may therefore assume that the Gaussian density is one at every point of $(P\times\R)\cap\partial\mathcal K^\infty$. Let $(p,t)$ be any such point. By Lemma~\ref{lem:compactness}, the convergence is smooth with multiplicity one near $(p,t)$. Since $P\subseteq K_s^\infty$ for all $s$, we may write $\partial K_s^\infty$ locally as a graph over $P$ whose height has one sign and vanishes at $(p,t)$. By the strong maximum principle, for some $\rho>0$ we have
\[
 \partial K_s^\infty\cap B_\rho(p)=P\cap B_\rho(p)\qquad(t-\rho^2<s\leq t).
\]
Since $P\subseteq K_s^\infty\subseteq K_t^\infty$ for $s\geq t$, we conclude that
\[
 \partial\mathcal K^\infty\cap Q_\rho(p,t)=(P\times\R)\cap Q_\rho(p,t).
\]

We have $K_t^\infty\ne P$ for every $t$. Indeed, if $K_t^\infty=P$ for some $t$, then $K_s^\infty=P$ for all $s>t$, with multiplicity two by Lemma~\ref{lem:multiplicity}\textup{(ii)}, a contradiction.

Fix $t\in\R$. Since $P\subsetneq K_t^\infty$ and $K_t^\infty$ contains no halfspace, we can choose an open halfspace $U$ bounded by $P$ such that
\[
 \partial K_t^\infty\cap U\ne\varnothing,\qquad \partial K_t^\infty\setminus U\ne\varnothing .
\]
For $s\in\R$, let
\[
 \mu_s^{\infty,+}=\mu_s^\infty\llcorner U,\qquad \mu_s^{\infty,-}=\mu_s^\infty-\mu_s^{\infty,+} .
\]
By the preceding identity, no sequence in $\partial\mathcal K^\infty\cap(U\times\R)$ can converge to a point of $P\times\R$. Hence the two spacetime supports are disjoint. Choose a smooth function $0\leq\chi\leq1$ equal to one near the first support and zero near the second. Applying Brakke's inequality to $\chi\varphi$ and $(1-\chi)\varphi$, we conclude that $\mu^{\infty,\pm}$ are integral Brakke flows.

Let $p_+\in\partial K_t^\infty\cap U$ and $p_-\in\partial K_t^\infty\setminus U$. Since $\mu^{\infty,\mp}$ vanishes near $(p_\pm,t)$, \eqref{eq:area}, Lemma~\ref{lem:compactness} and Huisken's monotonicity formula give
\[
\begin{aligned}
 1&\leq\lim_{\rho\downarrow0}\Theta_{\mu^\infty}(p_\pm,t,\rho)\\
 &=\lim_{\rho\downarrow0}\Theta_{\mu^{\infty,\pm}}(p_\pm,t,\rho)\\
 &\leq\Theta_{\mu^{\infty,\pm}}(p_\pm,t,r)
\end{aligned}
\]
for every $r>0$. On the other hand, by Section~\ref{sec:limits},
\[
\begin{aligned}
 2&\leq\Theta_{\mu^{\infty,+}}(p_+,t,r)+\Theta_{\mu^{\infty,-}}(p_-,t,r)\\
 &\leq\lim_{R\to\infty}\Theta_{\mu^{\infty,+}}(0,0,R)+\lim_{R\to\infty}\Theta_{\mu^{\infty,-}}(0,0,R)\\
 &=\lim_{R\to\infty}\Theta_{\mu^\infty}(0,0,R)\\
 &\leq2 .
\end{aligned}
\]
Consequently,
\[
 \Theta_{\mu^{\infty,\pm}}(p_\pm,t,r)=1\qquad(r>0).
\]
By Lemma~\ref{lem:compactness}, the flow is smooth near $(p_\pm,t)$. By equality in Huisken's monotonicity formula, each of the two flows coincides with its tangent hyperplane for $s<t$. Since $t$ was arbitrary, the flow consists of two disjoint stationary hyperplanes. As $K_t^\infty$ contains no halfspace, Lemma~\ref{lem:multiplicity} gives \textup{(ii)}.
\end{proof}

\begin{lemma}\label{lem:slab-distance}
Let $p\in\R^{n+1}$, $t\in\R$ and $R,T,h>0$. If $|\omega|=1$ and
\[
 K_t\cap\overline B_{2R}(p)\subseteq \{x:|\langle x-p,\omega\rangle|\leq h\},\qquad K_{t+T}\cap B_R(p)\ne\varnothing ,
\]
then
\begin{equation}\label{eq:slab-distance}
 \operatorname{dist}(p,K_t)\leq C(n)\left(1+\frac{R^2}{T}\right)h .
\end{equation}
The same estimate holds for $K_t^j$ and $K_t^\infty$.
\end{lemma}
\begin{proof}
By translation we may assume $p=0$ and $t=0$. Let
\[
 b=2n+1+\frac{R^2}{T},\qquad z=\langle x,\omega\rangle,\qquad F(x)=|x|^2-bz^2 .
\]
Suppose $\operatorname{dist}(0,K_0)>2bh$. By nesting, $2bh<R$ and
\[
\begin{aligned}
 F&>(4b^2-b)h^2>b^2h^2 &&\text{on }K_0\cap\overline B_{2R},\\
 F&\geq4R^2-bh^2>b^2h^2+R^2 &&\text{on }K_s\cap\partial B_{2R} \quad(0\leq s\leq T).
\end{aligned}
\]
Since $F<R^2$ somewhere on $K_T\cap B_R$, there is a first time $s\in(0,T)$ at which
\[
 \min_{K_s\cap\overline B_{2R}}F=b^2h^2+\frac{R^2}{T}s .
\]
Let $x$ be a point where the minimum is attained. Since $DF(x)=2(x-bz\omega)\ne0$, we have $x\in M_s\cap B_{2R}$ and $x-bz\omega\perp T_xM_s$. Hence
\[
\begin{aligned}
 |\nabla_{M_s}z|^2 =1-\frac{(b-1)^2z^2}{|x-bz\omega|^2}=\frac{F+(b-1)z^2}{F+b(b-1)z^2}\geq\frac{F}{F+b^2h^2}\geq\frac12 .
\end{aligned}
\]
On the other hand, by the choice of $s$,
\[
\begin{aligned}
 0&\geq(\partial_s-\Delta_{M_s})\left(F-\frac{R^2}{T}s\right)\\
 &=-2n+2b|\nabla_{M_s}z|^2-\frac{R^2}{T}\\
 &\geq b-2n-\frac{R^2}{T}\\
 &=1 ,
\end{aligned}
\]
a contradiction. This proves \eqref{eq:slab-distance} for $K_t$ and its rescalings.

It remains to prove \eqref{eq:slab-distance} for $K_t^\infty$. Let $x\in K_T^\infty\cap B_R$ and choose $(x_j,T_j)\in\mathcal K^j$ such that
\[
 (x_j,T_j)\longrightarrow(x,T).
\]
For all sufficiently large $j$, we have $T_j>0$ and $x_j\in B_R$. Applying \eqref{eq:slab-distance} with $T_j$ in place of $T$ and using local Hausdorff convergence, we obtain
\begin{align*}
 \operatorname{dist}(0,K_0^\infty)&\leq\liminf_{j\to\infty}\operatorname{dist}(0,K_0^j)\\
 &\leq C(n)\left(1+\frac{R^2}{T}\right)\limsup_{j\to\infty}\max_{y\in K_0^j\cap\overline B_{2R}}|\langle y,\omega\rangle|\\
 &\leq C(n)\left(1+\frac{R^2}{T}\right)h .\qedhere
\end{align*}
\end{proof}

\begin{lemma}\label{lem:slab-scale}
Let $P$ be a hyperplane through the origin. Suppose that $\mathcal K^j$ converges locally in the Hausdorff sense to $P\times\R$ in $Q_4$. Let $(x_j,t_j)\in\mathcal K^j\cap Q_3$. After passing to a subsequence, there exist $r_j\downarrow0$ such that the domains
\[
 r_j^{-1}(K^j_{t_j+r_j^2t}-x_j)
\]
converge locally in spacetime to a stationary closed slab of positive width containing the origin. The boundaries converge smoothly on compact subsets to the two faces of the slab.
\end{lemma}
\begin{proof}
Fix $\delta=\delta(n)>0$ sufficiently small. Let $r_j$ be the largest $r\in(0,1/2]$ for which at least one of the following conditions fails.
\begin{equation}\label{eq:slab-scale}
\begin{gathered}
 \mathcal K^j\cap\overline Q_r(x_j,t_j)\subseteq\{(y,\tau):|\langle y-x_j,\omega\rangle|<\delta r\}\quad\text{for some unit vector }\omega,\\
 \operatorname{dist}(x_j,K^j_{t_j+r^2})<r .
\end{gathered}
\end{equation}
Indeed, for fixed $j$,
\[
 \frac{K^j_{t_j}-x_j}{r}\longrightarrow\begin{cases}
 \R^{n+1}&\text{if }x_j\in\operatorname{Int}K^j_{t_j},\\
 \text{a halfspace}&\text{if }x_j\in M^j_{t_j}
 \end{cases}
 \qquad\text{as }r\downarrow0.
\]
Hence the first condition fails for all sufficiently small $r$. The first condition is open in $r$ by compactness, and the second is open since $K^j_{t_j+r^2}=K^j_{t_j}+R_jr^2e$ by \eqref{eq:translation}.

Consider the rescalings
\[
 \frac{K^j_{t_j+r_j^2\tau}-x_j}{r_j}=\frac{K_{(R_jr_j)^2\tau}-(p_j+R_jx_j-R_j^2t_je)}{R_jr_j} .
\]
By Lemma~\ref{lem:compactness}, along a subsequence the rescaled domains converge locally in the Hausdorff sense to $\mathcal K^\infty$ and the area measures converge weakly to $\mu_\tau^\infty$ for each $\tau\in\R$. We claim that
\[
 \mathcal K^\infty\cap Q_2\ne(\omega^\perp\times\R)\cap Q_2
\]
for every unit vector $\omega$. Otherwise, choose $(y_j,\tau_j)\to(0,2)$ in the rescaled domains with $\tau_j>1$. By local Hausdorff convergence and nesting,
\[
\begin{aligned}
 \sup_{(y,\tau)\in\mathcal K^j\cap\overline Q_{r_j}(x_j,t_j)}\frac{|\langle y-x_j,\omega\rangle|}{r_j}&\longrightarrow0,\\
 \frac{\operatorname{dist}(x_j,K^j_{t_j+r_j^2})}{r_j}&\leq |y_j|\longrightarrow0 .
\end{aligned}
\]
This contradicts the choice of $r_j$.

Suppose that $r_j$ is bounded away from zero along a subsequence. Since $(x_j,t_j)\in\mathcal K^j\cap Q_3$ and $\mathcal K^j\to P\times\R$ locally in $Q_4$, we have along this subsequence
\[
 \frac{\operatorname{dist}(x_j,P)}{r_j}\longrightarrow0 .
\]
Since $Q_{2r_j}(x_j,t_j)\subseteq Q_4$, the rescaled domains would converge locally in $Q_2$ to $P\times\R$, contrary to the preceding claim. Hence $r_j\to0$.

Fix $r\geq1$. For all sufficiently large $j$, \eqref{eq:slab-scale} holds at radius $2rr_j$. Passing to a subsequence, we may assume that the corresponding unit normals converge to $\omega_r$. By local Hausdorff convergence and nesting,
\begin{equation}\label{eq:slab-limit}
\begin{aligned}
 K_{-r^2}^\infty\cap\overline B_r&\subseteq\{y:|\langle y,\omega_r\rangle|\leq2\delta r\},\\
 \operatorname{dist}(0,K_{r^2}^\infty)&\leq\operatorname{dist}(0,K_{4r^2}^\infty)\\
 &\leq\liminf_{j\to\infty}\frac{\operatorname{dist}(x_j,K^j_{t_j+4r^2r_j^2})}{r_j}\\
 &\leq2r .
\end{aligned}
\end{equation}
In particular, for $r\geq1$ and $t\geq-r^2$,
\[
 \frac{|K_t^\infty\cap B_r|}{|B_r|}\leq\frac{|K_{-r^2}^\infty\cap B_r|}{|B_r|}\leq\frac{4\delta|B_1^n|}{|B_1^{n+1}|}<\frac12 .
\]
Letting $r\to\infty$ with $t$ fixed, we conclude that $K_t^\infty$ contains no halfspace.

Moreover, if $R_jr_j\to0$ along a subsequence, \eqref{eq:volume} and \eqref{eq:volume-convergence} give
\[
 0<c(n)\leq|K_0^\infty\cap B_1|\leq4\delta|B_1^n|,
\]
a contradiction for sufficiently small $\delta$. Hence
\[
 \liminf_{j\to\infty}R_jr_j>0 .
\]

Let $d(t)=\operatorname{dist}(0,K_t^\infty)$. For $t\geq1$, let $R=1+d(2t)$. By \eqref{eq:slab-limit},
\[
 R\leq1+2\sqrt{2t}\leq4\sqrt t,\qquad K_t^\infty\cap\overline B_{2R}\subseteq K_{-4R^2}^\infty\cap\overline B_{2R}\subseteq\{y:|\langle y,\omega_{2R}\rangle|\leq4\delta R\}.
\]
Since $K_{2t}^\infty\cap B_R\ne\varnothing$, \eqref{eq:slab-distance} gives
\[
 d(t)\leq4C(n)\delta R\left(1+\frac{R^2}{t}\right) \leq68C(n)\delta(1+d(2t))\leq\frac12(1+d(2t)).
\]
Iterating and applying \eqref{eq:slab-limit}, we obtain
\[
 d(t)\leq\sum_{\ell=1}^k2^{-\ell}+2^{-k}d(2^kt) \leq1+2^{1-k/2}\sqrt t\longrightarrow1 .
\]
Thus $\bigcap_{t\in\R}(K_t^\infty\cap\overline B_1)\ne\varnothing$ by nesting.

By Lemma~\ref{lem:eternal-slab} and the preceding claim, the limit is a stationary slab of positive width. Smooth convergence to both faces follows from Lemma~\ref{lem:multiplicity}\textup{(i)}.
\end{proof}

\begin{prop}\label{prop:two-sheets}
Let $P$ be a hyperplane through the origin with unit normal $\omega$. Suppose $\mathcal K^j\to P\times\R$ locally in the Hausdorff sense in $Q_4$. For all sufficiently large $j$ there exist smooth functions $f_j^-<f_j^+$ on $(P\cap B_1)\times(-1,1)$ such that
\[
 x+z\omega\in K_t^j\quad\Longleftrightarrow\quad f_j^-(x,t)\leq z\leq f_j^+(x,t) \qquad(x\in P\cap B_1,\ |z|<1,\ |t|<1).
\]
Both functions solve the graphical mean curvature flow equation and converge smoothly to zero on compact subsets. Moreover, $\partial_t f_j^-\geq0$ and $\partial_t f_j^+\leq0$.
\end{prop}
\begin{proof}
Following \cite[Lemma~8.3]{WhiteSize}, let
\[
 \Sigma_j=\{(x,t)\in\mathcal K^j:\overline B_r(x)\subseteq K_t^j,\, \#(\partial B_r(x)\cap M_t^j)\geq2\text{ for some }r>0\}.
\]
Fix $(x_j,t_j)\in\mathcal K^j\cap Q_3$. In the rescalings of Lemma~\ref{lem:slab-scale}, choose coordinates $(y,z)$ in which the limiting slab is $a\leq z\leq b$, $a<b$. We claim that the rescalings of $\Sigma_j$ converge smoothly to $z=(a+b)/2$.

Write either graph at time $s$ as $z=q_j(y,s)$. For $|y|,|s|\leq1$ and $a-1\leq z\leq b+1$, we have
\[
 |q_j(y,s)-z|<b-a+2
\]
for all sufficiently large $j$. Hence the squared distance from $(y,z)$ to this graph is given by
\[
 \min_{|y'-y|\leq b-a+2}\left(|y'-y|^2+(q_j(y',s)-z)^2\right).
\]
Since $q_j$ converges smoothly to a constant,
\[
 D_{y'}^2\left(|y'-y|^2+(q_j(y',s)-z)^2\right)\longrightarrow2\operatorname{Id}
\]
uniformly for $|y'-y|\leq b-a+2$. Thus the minimum is attained at a unique interior point depending smoothly on $(y,z,s)$.

Let $d_j^-$ and $d_j^+$ denote the distances to the lower and upper graphs, respectively. We obtain
\[
\begin{aligned}
 (d_j^-)^2-(d_j^+)^2&\longrightarrow(z-a)^2-(z-b)^2\\
 &=(b-a)(2z-a-b)
\end{aligned}
\]
smoothly on compact subsets. Since the rescaling of $\Sigma_j$ is given locally by
\[
 (d_j^-)^2-(d_j^+)^2=0,
\]
the implicit function theorem gives smooth convergence to the hyperplane $z=(a+b)/2$. Applying this to arbitrary sequences in $\overline{\Sigma_j}\cap Q_3\subseteq\mathcal K^j$, we conclude that $\Sigma_j\cap Q_3$ is a relatively closed smooth embedded hypersurface in $Q_3$ for large $j$.

As in the proof of \cite[Theorem~8.2]{WhiteSize}, the simple connectivity of $Q_3$ gives
\[
 Q_3\setminus \Sigma_j=U_j^+\mathbin{\dot\cup}U_j^-,\qquad \partial U_j^\pm\cap Q_3=\Sigma_j\cap Q_3,
\]
where $U_j^+$ and $U_j^-$ are open. For $|t|<9$, let
\[
 M_t^{j,\pm}=\{x\in M_t^j:(x,t)\in U_j^\pm\}.
\]
Since $\Sigma_j\cap\partial\mathcal K^j=\varnothing$, both flows are smooth and proper in $Q_3$.

We claim that
\[
 \lim_{j\to\infty}\sup_{\substack{(x,t)\in Q_2\\x\in M_t^{j,\pm}}}\operatorname{dist}(x,M_t^{j,\mp})=0 .
\]
Otherwise, along a subsequence we may assume that $(x_j,t_j)\in Q_2$, $x_j\in M_{t_j}^{j,+}$ and
\[
 \liminf_{j\to\infty}\operatorname{dist}(x_j,M_{t_j}^{j,-})>0 .
\]
After rescaling as in Lemma~\ref{lem:slab-scale}, one graph passes through the origin at time zero. The segment of the $z$-axis joining the two graphs crosses the rescaled $\Sigma_j$ exactly once. The other endpoint therefore corresponds to a point $y_j\in M_{t_j}^{j,-}$ with
\[
 \operatorname{dist}(x_j,M_{t_j}^{j,-})\leq|x_j-y_j|=(b-a+o(1))r_j\longrightarrow0 .
\]

Let $\mu_t^{j,\pm}=\mathcal H^n\llcorner M_t^{j,\pm}$. We claim that for $0<s\leq1/4$,
\[
 \limsup_{j\to\infty}\sup_{\substack{(x,t)\in Q_2,\ x\in M_t^{j,\pm}\\0<r\leq s}}\Theta_{\mu^{j,\pm}}(x,t,r)\leq1+Cs^2 .
\]
Fix $(x,t)\in Q_{5/2}$ and choose $\chi\in C_c^\infty(B_3)$ with $0\leq\chi\leq1$ and $\chi=1$ on $B_{11/4}$. Since $|x-y|\geq1/4$ on the support of $1-\chi$, we have $\Phi_{x,t}(y,\tau)\leq C(t-\tau)$ there. For $0<t-\tau\leq1/16$, Huisken's monotonicity formula and \eqref{eq:area} give
\[
 \frac{d}{d\tau}\int\chi\Phi_{x,t}\,d\mu_\tau^{j,\pm}\leq-\int\Phi_{x,t}\operatorname{tr}_{TM_\tau^j}D^2\chi\,d\mu_\tau^{j,\pm}\leq C.
\]
Integrating from $t-s^2$ to $t-r^2$ and using \eqref{eq:area}, we obtain for $0<r\leq s\leq1/4$
\[
\begin{aligned}
 \Theta_{\mu^{j,\pm}}(x,t,r)&\leq\int\chi\Phi_{x,t}(\cdot,t-r^2)\,d\mu_{t-r^2}^{j,\pm}+Cr^2\\
 &\leq\int\chi\Phi_{x,t}(\cdot,t-s^2)\,d\mu_{t-s^2}^{j,\pm}+Cs^2\\
 &\leq\Theta_{\mu^{j,\pm}}(x,t,s)+Cs^2 .
\end{aligned}
\]
Letting $r\downarrow0$, we obtain $1\leq\Theta_{\mu^{j,\pm}}(x,t,s)+Cs^2$ whenever $x\in M_t^{j,\pm}$.

Let $(x,t)\in Q_2$ with $x\in M_t^{j,\pm}$ and let $y\in M_t^{j,\mp}\cap B_{5/2}$. Since $\mu_{t-s^2}^{j,\mp}\leq\mu_{t-s^2}^j$, integrating \eqref{eq:gaussian-derivatives} along the segment joining $x$ to $y$ gives
\[
 \left|\Theta_{\mu^{j,\mp}}(x,t,s)-\Theta_{\mu^{j,\mp}}(y,t,s)\right|\leq C\frac{|x-y|}{s}.
\]
Hence, by Proposition~\ref{prop:backward-limits},
\[
\begin{aligned}
 1+\Theta_{\mu^{j,\pm}}(x,t,r) &\leq\Theta_{\mu^{j,\pm}}(x,t,s)+\Theta_{\mu^{j,\mp}}(y,t,s)+Cs^2\\
 &\leq\Theta_{\mu^j}(x,t,s)+C\frac{|x-y|}{s}+Cs^2\\
 &\leq2+C\frac{|x-y|}{s}+Cs^2 .
\end{aligned}
\]
Taking the infimum over $y$ and using the distance estimate above proves the claim.

By Lemma~\ref{lem:compactness} and the same distance estimate, both flows $M_t^{j,+}$ and $M_t^{j,-}$ converge locally in the Hausdorff sense to $P\times\R$ in $Q_2$. Taking $s>0$ sufficiently small and applying White's local regularity theorem \cite[Theorems~2.6 and~3.1]{WhiteRegularity} to each flow separately, we conclude that the convergence is smooth with multiplicity one on compact subsets of $Q_2$.

Let $f_j^\pm$ denote the heights of $M_t^{j,\pm}$ over $P$. Interchanging the signs if necessary, we may assume that $f_j^-<f_j^+$. Since $x\pm\omega\notin K_t^j$ for $x\in P\cap B_1$ and $|t|<1$, the interval between the graphs lies in $K_t^j$. By the graphical mean curvature flow equation and nesting,
\begin{align*}
 \partial_t f_j^- &=\sum_{a,b=1}^n\left(\delta_{ab} -\frac{\partial_a f_j^-\,\partial_b f_j^-}{1+|Df_j^-|^2}\right) \partial_{ab}f_j^-\geq0,\\
 \partial_t f_j^+ &=\sum_{a,b=1}^n\left(\delta_{ab} -\frac{\partial_a f_j^+\,\partial_b f_j^+}{1+|Df_j^+|^2}\right) \partial_{ab}f_j^+\leq0 . \qedhere
\end{align*}
\end{proof}

\section{Exclusion of the double plane}\label{sec:double-plane}

Suppose $2\leq n\leq7$. By Proposition~\ref{prop:backward-limits}, if one backward limit is a hyperplane of multiplicity two, then so is every backward limit.

\begin{lemma}\label{lem:separation}
Let $p_j=0$ and $R_j\to\infty$. Suppose that $\mathcal K^j$ converges locally in $\R^{n+1}\times(-\infty,0)$ to $P\times(-\infty,0)$, where $P$ is a hyperplane through the origin with unit normal $\omega$. For $x\in P$ and $t<0$, let
\[
 w_j(x,t)=\mathcal H^1\{z\in(-1,1):x+z\omega\in K_t^j\}.
\]
Then for every $\varepsilon>0$,
\[
 R_j\sup_{x\in P\cap B_1}w_j(x,-1)=(1+o(1))\frac{|K_{-R_j^2}\cap B_{R_j}|}{|B_{R_j}^n|}=o(R_j^\varepsilon).
\]
\end{lemma}
\begin{proof}
Fix $L>4$ and $0<r<1/4$. Cover $(P\cap\overline B_{2L})\times[-1-4L^2,-1]$ by finitely many cylinders $Q_r(x,t)$ centered in this set. By local Hausdorff convergence, $x+z\omega\notin K_t^j$ for $(x,t)$ in this set, $r\leq|z|\leq2$ and all sufficiently large $j$. Applying Proposition~\ref{prop:two-sheets} in each $Q_{4r}(x,t)$ after translation and dilation, we obtain
\[
 \{z\in(-1,1):x+z\omega\in K_t^j\}=[f_j^-(x,t),f_j^+(x,t)]
\]
on $(P\cap\overline B_{2L})\times[-1-4L^2,-1]$, where $f_j^-<f_j^+$ converge smoothly to zero. In particular,
\[
 w_j=f_j^+-f_j^->0,\qquad \partial_t w_j\leq0 .
\]

Following \cite[proof of Theorem~9.1]{WhiteSize}, we subtract the graphical mean curvature flow equations to obtain
\[
 \partial_t w_j=\sum_{a,b=1}^n\left(\delta_{ab}-\frac{\partial_a f_j^+\,\partial_b f_j^+}{1+|Df_j^+|^2}\right)\partial_{ab}w_j+\langle X_j,Dw_j\rangle ,
\]
where $|X_j|\leq C(|Df_j^-|+|Df_j^+|)|D^2f_j^-|$ by the mean value theorem. Hence
\[
 \sup_{(P\cap B_{2L})\times[-1-4L^2,-1]}\bigl(|Df_j^+|+L|X_j|\bigr)\longrightarrow0\qquad\text{as }j\to\infty .
\]
Since $\partial_t w_j\leq0$, the parabolic Harnack inequality gives, for all sufficiently large $j$,
\[
 \sup_{(P\cap B_L)\times[-1-L^2,-1]}w_j\leq\sup_{P\cap B_L}w_j(\cdot,-1-2L^2)\leq Cw_j(0,-1).
\]
By the interior H\"older estimate,
\[
\begin{aligned}
 \sup_{(P\cap B_2)\times[-2,-1]}|w_j-w_j(0,-1)|&\leq CL^{-\alpha}\sup_{(P\cap B_L)\times[-1-L^2,-1]}w_j\\
 &\leq CL^{-\alpha}w_j(0,-1),
\end{aligned}
\]
where $C$ and $\alpha\in(0,1)$ depend only on $n$. Dividing by $w_j(0,-1)$, letting $j\to\infty$ and then $L\to\infty$, we obtain
\begin{equation}\label{eq:normalized-separation}
 \frac{w_j(x,t)}{w_j(0,-1)}\longrightarrow1 \quad\text{uniformly on }(P\cap B_2)\times[-2,-1].
\end{equation}

For $\tau=1,2$ and $0<\delta<1$, Fubini's theorem gives, for all large $j$,
\[
 \int_{P\cap B_{\sqrt\tau-\delta}}w_j(x,-\tau)\,dx \leq |K^j_{-\tau}\cap B_{\sqrt\tau}| \leq\int_{P\cap B_{\sqrt\tau}}w_j(x,-\tau)\,dx .
\]
Dividing by $w_j(0,-1)$, letting $j\to\infty$ and then $\delta\downarrow0$, we obtain by \eqref{eq:normalized-separation}
\[
 \frac{|K_{-\tau R_j^2}\cap B_{\sqrt\tau R_j}|}{|B_{\sqrt\tau R_j}^n|} =R_j\frac{|K^j_{-\tau}\cap B_{\sqrt\tau}|}{|B_{\sqrt\tau}^n|} =(1+o(1))R_jw_j(0,-1).
\]
By Lemma~\ref{lem:multiplicity}, the limit has multiplicity two. By Lemma~\ref{lem:compactness} and Proposition~\ref{prop:backward-limits}, the same calculation applies to a subsequence of any sequence $R_j\to\infty$. Taking $s=R_j^2$, we conclude that
\[
 \lim_{s\to\infty}\frac{|K_{-2s}\cap B_{\sqrt{2s}}|} {|K_{-s}\cap B_{\sqrt s}|}=2^{n/2}.
\]
For every $\varepsilon>0$ and all sufficiently large $s$,
\[
 |K_{-2s}\cap B_{\sqrt{2s}}| \leq 2^{n/2+\varepsilon/4}|K_{-s}\cap B_{\sqrt s}|.
\]
Iterating gives $|K_{-s}\cap B_{\sqrt s}|\leq C_\varepsilon s^{n/2+\varepsilon/4}$. Hence, by \eqref{eq:normalized-separation},
\[
 R_j\sup_{P\cap B_1}w_j(\cdot,-1) =(1+o(1))\frac{|K_{-R_j^2}\cap B_{R_j}|}{|B_{R_j}^n|} \leq C_\varepsilon R_j^{\varepsilon/2}=o(R_j^\varepsilon). \qedhere
\]
\end{proof}

\begin{lemma}\label{lem:large-disks}
Suppose that a backward limit is a hyperplane of multiplicity two. Let $R=s^{2/3}$. For all sufficiently large $s$ there exist a hyperplane $P$ through the origin with unit normal $\omega$ and smooth functions $f^-<f^+$ on $(P\cap B_R)\times[-4R^2,-s]$ such that
\[
 x+z\omega\in K_t\quad\Longleftrightarrow\quad f^-(x,t)\leq z\leq f^+(x,t)\qquad(|z|<R).
\]
Moreover,
\[
 \sup(|Df^-|+|Df^+|)\leq1,\qquad \sup(|f^-|+|f^+|)=o(s^\varepsilon)\qquad(\varepsilon>0).
\]
\end{lemma}
\begin{proof}
For all sufficiently large $s$ we can choose orthonormal coordinates such that
\[
 (x,z)\in K_{-R^4}\quad\Longleftrightarrow\quad u^-(x)\leq z\leq u^+(x)\qquad(|x|<8R,\ |z|<8R),
\]
and
\[
 R^2\sup_{B_{8R}^n}|D^2u^+|\leq1,\qquad \sup_{B_{8R}^n}(u^+-u^-) \leq 2\frac{|K_{-R^4}\cap B_{R^2}|}{|B_{R^2}^n|} .
\]
Suppose this fails along a sequence $s\to\infty$. By Lemma~\ref{lem:compactness} and Proposition~\ref{prop:backward-limits}, a subsequence of the rescalings by $R^{-2}$ converges to a double plane. Since $8R/R^2\to0$, smooth convergence of the two sheets at rescaled time $-1$ and Lemma~\ref{lem:separation} give both estimates, a contradiction.

Since $u^-(0)\leq0\leq u^+(0)$, Taylor's formula gives, for $(x,z)\in K_{-R^4}\cap\overline B_{6R}$,
\[
\begin{aligned}
 |z-\langle Du^+(0),x\rangle| &\leq u^+(x)-u^-(x)+u^+(0) +\tfrac12|x|^2\sup_{B_{8R}^n}|D^2u^+|\\
 &\leq 2\sup_{B_{8R}^n}(u^+-u^-)+18 .
\end{aligned}
\]
Let $P=\{(x,z):z=\langle Du^+(0),x\rangle\}$ and let $\omega$ be a unit normal to $P$. By \eqref{eq:sweep} and the volume estimate in the proof of Lemma~\ref{lem:separation},
\begin{equation}\label{eq:large-slab}
 \sup_{\substack{-R^4\leq t\leq0\\y\in K_t\cap\overline B_{6R}}} |\langle y,\omega\rangle| \leq 4\frac{|K_{-R^4}\cap B_{R^2}|}{|B_{R^2}^n|}+18 =o(s^\varepsilon)\qquad(\varepsilon>0).
\end{equation}
For $x\in P\cap B_{2R}$ we have $\overline B_{4R}(x)\subset B_{6R}$ and $0\in K_0\cap B_{2R}(x)$. Applying \eqref{eq:slab-distance} with radius $2R$ and $T=s/2$, we obtain by \eqref{eq:large-slab}
\begin{equation}\label{eq:large-disk-distance}
 \sup_{x\in P\cap B_{2R}}\operatorname{dist}(x,K_{-s/2}) \leq C\left(1+\frac{R^2}{s}\right)s^{1/12} \leq Cs^{5/12}=o(\sqrt s).
\end{equation}

Let $r=\sqrt s/10$. For $x\in P\cap B_R$ and $-4R^2\leq t\leq-s$, we have
\[
 Q_{4r}(x,t)\subset B_{2R}\times[-R^4,-s/2].
\]
By \eqref{eq:large-slab}, \eqref{eq:large-disk-distance} and nesting, for $|\tau-t|<16r^2$ we obtain
\[
\begin{aligned}
 \sup_{y\in K_\tau\cap B_{4r}(x)}\operatorname{dist}(y,P)&=o(s^{1/12}),\\
 \sup_{y\in P\cap B_{4r}(x)}\operatorname{dist}(y,K_\tau)&\leq\sup_{y\in P\cap B_{2R}}\operatorname{dist}(y,K_{-s/2})\leq Cs^{5/12}.
\end{aligned}
\]
We claim that for all sufficiently large $s$ and $|\tau-t|<r^2/4$, the intersection of $K_\tau$ with
\[
 \{y+z\omega:y\in P\cap B_{r/2}(x),\ |z|<r/2\}
\]
is the region between two smooth graphs over $P\cap B_{r/2}(x)$ with gradients of norm at most one.

Suppose otherwise. Choose $s_j\to\infty$ and corresponding points $(x_j,t_j)$ for which the assertion fails. Let $r_j=\sqrt{s_j}/10$. Passing to a subsequence, we may assume that the corresponding unit normals $\omega_j$ converge to $\omega_\infty$. Since $s_j^{5/12}=o(r_j)$, the preceding estimates give
\[
 \{(y,\tau):x_j+r_jy\in K_{t_j+r_j^2\tau}\}\longrightarrow\omega_\infty^\perp\times\R
\]
locally in the Hausdorff sense in $Q_4$. By Proposition~\ref{prop:two-sheets}, the boundaries converge smoothly in two sheets to $\omega_\infty^\perp$. Since $\omega_j\to\omega_\infty$, orthogonal projection onto $\omega_j^\perp$ gives two graphs over $\omega_j^\perp\cap B_{1/2}$ with gradients converging uniformly to zero for $|\tau|<1/4$, a contradiction.

For $y\in P\cap B_{r/2}(x)$ and $|\tau-t|<r^2/4$, we obtain by \eqref{eq:large-slab}
\[
\begin{aligned}
 \{z\in(-R,R):y+z\omega\in K_\tau\} &=\{z\in(-r/2,r/2):y+z\omega\in K_\tau\}\\
 &=[f^-(y,\tau),f^+(y,\tau)] .
\end{aligned}
\]
The endpoints agree on overlaps. The height estimate follows from \eqref{eq:large-slab}.
\end{proof}

\begin{prop}\label{prop:cylindrical-limits}
Every backward limit is a shrinking round cylinder of multiplicity one.
\end{prop}
\begin{proof}
Suppose otherwise. By Proposition~\ref{prop:backward-limits}, a backward limit is a hyperplane of multiplicity two. Let $R=s^{2/3}$ and let $f^-<f^+$ be given by Lemma~\ref{lem:large-disks}. For $v=f^-$ and $v=f^+$ we have
\[
 \tfrac12|\xi|^2\leq|\xi|^2-\frac{\langle Dv,\xi\rangle^2}{1+|Dv|^2} \leq|\xi|^2 .
\]
The interior H\"older estimate of Krylov-Safonov \cite{KrylovSafonov} applied to the graphical mean curvature flow equation gives, for some $\alpha\in(0,1)$ depending only on $n$,
\[
\begin{aligned}
 \sup_{x\in P\cap B_{R/4}}|v(x,-2s)-v(x,-s)| &\leq C\left(\frac{\sqrt s}{R}\right)^\alpha \sup_{(P\cap B_R)\times[-4R^2,-s]}|v|\\
 &\leq Cs^{-\alpha/6}s^{\alpha/12}=Cs^{-\alpha/12}.
\end{aligned}
\]

Since
\[
 \operatorname{dist}(0,M_{-s}) \leq\min\{|f^-(0,-s)|,|f^+(0,-s)|\}=o(\sqrt s),
\]
a closest point of $M_{-s}$ to the origin has the form $x+v(x,-s)\omega$ with $x\in P\cap B_{R/4}$. By nesting,
\[
\begin{aligned}
 0&\leq\operatorname{dist}(0,M_{-2s})-\operatorname{dist}(0,M_{-s})\\
 &\leq|x+v(x,-2s)\omega|-|x+v(x,-s)\omega|\\
 &\leq|v(x,-2s)-v(x,-s)|\\
 &\leq Cs^{-\alpha/12}.
\end{aligned}
\]
Summing over dyadic scales and using \eqref{eq:sweep}, we obtain
\begin{align*}
 \infty=\lim_{j\to\infty}\operatorname{dist}(0,M_{-2^js}) &\leq\operatorname{dist}(0,M_{-s})+C\sum_{i=0}^{\infty}(2^is)^{-\alpha/12}\\
 &\leq\operatorname{dist}(0,M_{-s})+Cs^{-\alpha/12}\\
 &<\infty . \qedhere
\end{align*}
\end{proof}

\section{Proof of Theorem~\ref{thm:convexity}}\label{sec:convexity}

Let $2\leq n\leq7$ and let $M_t$ be the graph of $u+t$. Since $M_t$ is smooth and properly embedded, the measures $\mathcal H^n\llcorner M_t$, $t\in\R$, form a unit-regular integral Brakke flow. By Lemma~\ref{lem:compactness} and Propositions~\ref{prop:backward-limits} and~\ref{prop:cylindrical-limits}, there exist a sequence $R_j\to\infty$ and an integer $1\leq k\leq n-1$ such that, after a fixed rotation,
\[
 R_j^{-1}M_{R_j^2t}\longrightarrow \R^{n-k}\times\mathbb S^k(\sqrt{-2kt})\qquad(t<0).
\]
By Lemma~\ref{lem:multiplicity}, the convergence is smooth with multiplicity one on compact subsets of $\R^{n+1}\times(-\infty,0)$.

Fix $\delta>0$ sufficiently small. Taking $t=-1$, we obtain an $(n,n-k,\delta)$-neck centered at the origin at time $-R_j^2$ and scale $R_j$ for all large $j$. By \cite[Corollary~5.98]{BamlerLaiCylindrical}, the same convergence holds as $R\to\infty$ without passing to a subsequence. Thus the flow is asymptotically $(n,n-k)$-cylindrical in the sense of \cite[Definition~1.1]{BamlerLaiClassification}, and $M_0$ is convex by \cite[Theorem~1.2]{BamlerLaiClassification}.

For the outward unit normal $\nu$ of $K_0$ we have
\[
 \nu=\frac{(Du,-1)}{\sqrt{1+|Du|^2}},\qquad H=-\langle\nu,e\rangle=\frac{1}{\sqrt{1+|Du|^2}}>0 .
\]
Thus the second fundamental form with respect to $\nu$ is nonnegative. For every $\xi\in\R^n$ we obtain
\[
\begin{aligned}
 0\leq\langle D_{(\xi,D_\xi u)}\nu,(\xi,D_\xi u)\rangle
 =-\langle\nu,(0,D^2u(\xi,\xi))\rangle =\frac{D^2u(\xi,\xi)}{\sqrt{1+|Du|^2}}.
\end{aligned}
\]
Hence $u$ is convex. \qed


\end{document}